\documentclass[11pt,a4paper]{article}
\usepackage[margin=26mm]{geometry}
\usepackage{amsmath,amssymb,amsthm}
\usepackage[hidelinks]{hyperref}
\hypersetup{pdftitle={The Hofbauer-Sigmund conjecture for three-species Lotka-Volterra systems},
 pdfauthor={Haoyu Albert Wang, Yuxiu Shao, Wei P. Dai}}
\newcommand{\email}[1]{\href{mailto:#1}{\nolinkurl{#1}}}
\newtheorem*{conjecture}{Hofbauer--Sigmund conjecture~{\normalfont\cite{HS88,HS98}}}
\newtheorem{theorem}{Theorem}
\newtheorem{lemma}{Lemma}
\DeclareMathOperator{\diag}{diag}
\DeclareMathOperator{\tr}{tr}
\newcommand{\R}{\mathbb R}
\newcommand{\ep}{\varepsilon}
\newcommand{\proofstep}[1]{\par\smallskip\noindent\textbf{#1.}\enspace}
\newcommand{\ip}[1]{\langle #1\rangle_V}
\title{The Hofbauer--Sigmund conjecture for\\ three-species Lotka--Volterra systems}
\author{Haoyu Albert Wang$^{1,2}$\qquad Yuxiu Shao$^3$\qquad Wei P. Dai$^1$}
\date{\small $^1$Research Institute of Intelligent Complex Systems, Fudan University\\
 $^2$Institute of Science and Technology for Brain-Inspired Intelligence, Fudan University\\
 $^3$Universit\'e C\^ote d'Azur, Laboratoire J.\ A.\ Dieudonn\'e, Parc Valrose,\\
 06108 Nice Cedex 2, France\\[3pt]
 \footnotesize\email{haoyuwang18@fudan.edu.cn}\quad
 \email{Yuxiu.SHAO@univ-cotedazur.fr}\quad\email{weidai@fudan.edu.cn}}
\begin{document}
\maketitle
\begin{abstract}
We prove the Hofbauer--Sigmund conjecture for three-species Lotka--Volterra
systems. A positive equilibrium is globally asymptotically stable whenever
the interaction matrix is $D$-stable. A sign lemma for the dual problem of
diagonal stability yields a correction to the classical Volterra function
that depends only on a linear combination of two logarithmic coordinates.
\end{abstract}

\section{Introduction}

Consider the $n$-species Lotka--Volterra system
\begin{equation}\label{lv}
  \dot x_i=-x_i[B(x-p)]_i,\qquad p\in(0,\infty)^n,\quad B\in\R^{n\times n}.
\end{equation}
The interaction matrix $-B$ is $D$-stable if $-DB$ is Hurwitz for every
positive diagonal matrix $D$. Since the Jacobian at $p$ is $-\diag(p)B$,
this is equivalent to local exponential stability of the equilibrium
for every choice of $p>0$.

\begin{conjecture}
Let $n\ge1$ and $p\in(0,\infty)^n$. If $-B$ is $D$-stable, then $p$ is
globally asymptotically stable for \eqref{lv} in $(0,\infty)^n$.
\end{conjecture}

The conjecture holds for $n\le2$ (see \cite{LL} and the block argument in Section~\ref{red}).
Lu and Takeuchi \cite{LT93,LTqual} proved it in all dimensions under the
stronger assumption of qualitative stability. Under $D$-stability alone,
Hong and Pego \cite{HP} ruled out boundary equilibria with a Hurwitz Jacobian.

A recent computer-assisted proof \cite{AIM} gives a four-species
counterexample with a nonconstant positive periodic orbit. Adjoining
uncoupled logistic equations preserves $D$-stability and extends the
counterexample to every $n\ge4$. We settle the remaining case $n=3$.

\begin{theorem}\label{main}
Let $n=3$ and suppose that $-B$ is $D$-stable. Then every solution of
\eqref{lv} with $x(0)>0$ exists for all $t\ge0$ and converges to $p$.
In particular, $p$ is globally asymptotically stable in $(0,\infty)^3$.
\end{theorem}

The classical Volterra function gives global stability if
$PB+B^TP\succ0$ for some positive diagonal $P$ \cite{Goh}.
For $n=3$, Lu and Takeuchi \cite{LT94} showed that $PB+B^TP\succeq0$
suffices if $-\diag(p)B$ is Hurwitz. Even this weaker condition
need not follow from $D$-stability (cf.~\cite{HSh}).

For the following matrix $B$ and any $D=\diag(d_i)>0$, direct calculation gives
\[
 B=\begin{pmatrix}1&1&1\\0&0&1\\-1&-2&0\end{pmatrix},\qquad
 \det(\lambda I+DB)=\lambda^3+d_1\lambda^2+
 d_3(d_1+2d_2)\lambda+d_1d_2d_3 .
\]
Thus $-B$ is $D$-stable by the Routh--Hurwitz criterion, yet the leading
principal minor of order two of $PB+B^TP$ is $-P_{11}^2$.
For background see \cite{Logofet,Takeuchi}. Other approaches use the
second additive compound \cite{LL} or generalized Volterra functions \cite{Kar}.

A search for periodic orbits inspired by \cite{WSD} led us to the dual
criterion for diagonal stability \cite{BBP}. The signs in Lemma~\ref{sign}
guide the choice of the term to correct in the dissipation.
Lemma~\ref{scalar} constructs the correction by constrained minimization.

\section{Reductions}\label{red}

Throughout the proof, assume $n=3$ and $-B$ is $D$-stable.
Since $-\diag(p)B$ is Hurwitz, $p$ is locally exponentially stable.
It remains to prove forward completeness and convergence for all positive initial data.

We use logarithmic coordinates as in \cite[Eq.~(4.3)]{LL}, centered
at $p$. With $y_i=\log(x_i/p_i)$ and $z_i=p_i(e^{y_i}-1)$ we have
\begin{equation}\label{log}
 \dot y=-Bz,\qquad z_i=f_i(y_i),\qquad I_f(u)=\int_0^u f(t)\,dt .
\end{equation}
For diagonal $P$ write $W_P(y)=\sum_iP_{ii}I_{f_i}(y_i)$.
To normalize $B$ we allow permutations and the change
\begin{equation}\label{scale}
 (y,z,B)\longmapsto (SRy,Sz,SRBS^{-1})
\end{equation}
where $S,R$ are diagonal, $S$ is nonsingular and $R>0$.
This preserves $D$-stability since $-DSRBS^{-1}$ is similar to $-(DR)B$.
In the new coordinates, with $\theta=u/(S_{ii}R_{ii})$, we have
\[
 f_i(u)=S_{ii}p_i(e^\theta-1),\qquad
 I_{f_i}(u)=S_{ii}^2R_{ii}p_i(e^\theta-1-\theta).
\]
Thus $f_i(0)=0$, $f_i'>0$ and $I_{f_i}$ tends to infinity at both ends.
Moreover $|f_i|\le c_0(1+I_{f_i})$, since $f_i$ is bounded for $\theta\le0$
and $e^\theta-1-\theta\sim e^\theta$ as $\theta\to\infty$. Boundedness of $y$ on its
maximal forward interval implies forward completeness and
precompactness in the open orthant.

For reducible $B$ we use the block argument of Lu and Takeuchi
\cite{LT95} (see \cite[Theorem~1]{LT93}). In block lower triangular
form each irreducible diagonal block $M$ has order at most two and
$-M$ is $D$-stable. We choose a positive diagonal $P$ so that
$z^TPMz\ge0$ and only the zero orbit of the unforced block has
identically zero dissipation. For $M=(a)$ we have $a>0$ and take $P=1$.
For $M=\left(\begin{smallmatrix}a&b\\c&d\end{smallmatrix}\right)$,
irreducibility gives $bc\ne0$, and $D$-stability gives
$a,d\ge0$, $a+d>0$ and $ad>bc$. Use Goh's choice of weights
\cite[Sec.~3]{Goh76}, $P=\diag(|c/b|,1)$.
If $bc>0$, then $PM+M^TP$ is positive definite, with determinant
$4|c/b|(ad-bc)$. If $bc<0$, the dissipation is $a|c/b|z_1^2+dz_2^2$.
If it vanishes along an unforced orbit, one coordinate vanishes identically
and its equation forces the other to vanish as well.

We proceed by induction (cf.~Hofbauer and So \cite{HSo}).
Once the preceding blocks converge, their Hurwitz linearization gives
exponential decay. Thus the forcing $\rho$ on the next block is
integrable, with $\rho=0$ for the first block. The block energy satisfies
\[
 \dot W_P=-z^TPMz+z^TP\rho,\qquad |z^TP\rho|\le c_1|\rho|(1+W_P).
\]
Gronwall's inequality bounds $W_P$ and hence the block variables,
giving forward completeness. Since $z^TP\rho$ is integrable and
$W_P\ge0$, $W_P$ has a limit. On the $\omega$-limit set of the combined
blocks $\rho=0$ and $W_P$ is constant. The zero-dissipation property
gives convergence of the new block to zero.

Henceforth $B$ is irreducible. We shall use the sufficient condition
\begin{equation}\label{plain}
 z^TPBz\ge0\quad\text{for all }z,\qquad P\ne0\ \text{diagonal},\quad P\ge0 .
\end{equation}
Irreducibility gives $P>0$ by \cite[Corollary~3.10]{HSh} applied
to $B^T$. Indeed, $P_{jj}=0$ forces column $j$ of $PB+B^TP$ to vanish,
so $b_{ij}=0$ whenever $P_{ii}>0$. Lu and Takeuchi's theorem
\cite{LT94} now applies with weight $S^2RP$ in the original
coordinates.

\section{A sign lemma}

We seek to split $-\dot W_P=z^TPBz$ into a nonnegative quadratic form
and a term $kT$ involving only two coordinates.

Write $a_i=b_{ii}$, let $m_i$ be the complementary principal minor,
and put $\delta=\det B$. To handle vanishing principal minors we use
Cain's theorem and its first corollary \cite{Cain}. They give
$a_i,m_i\ge0$, $\delta>0$ and $D$-stability of $-(B+\ep I)$ for
$\ep>0$. All principal minors of $B+\ep I$ are positive.

For a quadratic form $T(z)=z^TM_Tz$ write $\ip{T}=\tr(M_TV)$ and define
\[
 \mathcal C_B=\{V=V^T\succeq0:\ \tr V=1,\ \diag(BV)=0\}.
\]
This is the trace-one section of the cone studied by Shasha and Berman
\cite{SB}, denoted by $B_0(B^T)$ in \cite{HSh}.
For any invertible $B$, averaging \eqref{log} and
$\frac{d}{dt}I_{f_i}(y_i)=-z_i(Bz)_i$ over a nonconstant periodic
orbit gives $\overline z=0$ and $\diag(B\overline{zz^T})=0$.
Thus its covariance matrix, normalized to have trace one, belongs
to $\mathcal C_B$.

For $a_i\ge0$, Hershkowitz and Shasha's refinement
\cite[Theorem~4.10]{HSh} of the Barker--Berman--Plemmons criterion
\cite{BBP} gives $\mathcal C_B=\varnothing$ if and only if
$PB+B^TP\succ0$ for some positive diagonal $P$. We need a variant
with an extra quadratic form (cf.~\cite[Theorem~2.7]{CHS}). If $\mathcal C_B$ is nonempty and
$\ip{T}<0$ throughout $\mathcal C_B$, there are a diagonal $P$ and $k>0$ with
\begin{equation}\label{sep}
 Q(z)=z^TPBz-kT(z)>0\qquad(z\ne0).
\end{equation}
Indeed, the pairs $(\diag(BV),\ip{T})$ for $V\succeq0$ of trace one form
a compact convex set disjoint from $\{0\}\times[0,\infty)$. Strict
separation \cite[Corollary~11.4.2]{Rock} gives a linear functional
positive on this set and nonpositive on the ray. Its last coefficient
is $-k<0$ since $\mathcal C_B\ne\varnothing$.
Taking $V=zz^T/\|z\|^2$ gives \eqref{sep}.
If $\mathcal C_B$ is empty, separating the first projection from zero
gives \eqref{sep} with $k=0$. In either case, if $T(e_i)\ge0$ for all
$i$, then $P_{ii}a_i>kT(e_i)\ge0$, so $P>0$ since $a_i\ge0$.

To test products of the form $z_j(Bz)_i$, note that
$\ip{z_j(Bz)_i}=(BV)_{ij}$. Inequality \eqref{dom} also follows
from the criteria of Cain \cite{Cain} and Kraaijevanger \cite[Theorem~4.1]{Kr}.

\begin{lemma}\label{sign}
Suppose $B$ has positive principal minors, $-B$ is $D$-stable and
$\mathcal C_B\ne\varnothing$. There is a unique index $s$ such that
\begin{equation}\label{dom}
 a_sm_s\ge\delta+\sum_{i\ne s}a_im_i .
\end{equation}
On $\mathcal C_B$ every off-diagonal entry of $K=BV$ has a fixed
nonzero sign, and $K_{si}K_{is}>0$ for $i\ne s$.
\end{lemma}

\begin{proof}
Every principal block $M$ of order two admits a positive diagonal $H$
with $HM+M^TH\succ0$. In the notation of Section~\ref{red}, $a,d,ad-bc>0$,
so for $bc\ne0$ the same weights work. If $bc=0$, take $H=\diag(t,1)$
with $(tb+c)^2<4tad$. This holds for large $t$ if $b=0$, small $t>0$
if $c=0$, and all $t>0$ if both vanish.

For $V\in\mathcal C_B$ we have $V_{jj}>0$ for every $j$. Otherwise
row and column $j$ vanish, leaving a nonzero principal block $U\succeq0$
with $\diag(MU)=0$, contrary to
$2\tr(HMU)=\tr((HM+M^TH)U)>0$.
Since $B$ is invertible, column $j$ of $K$ is nonzero.
If $K_{ij}=0$ for $i\ne j$, then $K_{\ell j}\ne0$ for the remaining
index $\ell$. From $V=B^{-1}K$ we get
\[
 V_{\ell j}K_{\ell j}=(B^{-1})_{\ell\ell}K_{\ell j}^2
 =\frac{m_\ell}{\delta}K_{\ell j}^2>0 .
\]
For $I=(i,\ell)$ take $M=B_{I,I}$ and the Schur complement
$U=V_{I,I}-V_{I,j}V_{j,I}/V_{jj}\succeq0$. Then
\[
 MU=K_{I,I}-K_{I,j}V_{j,I}/V_{jj},\qquad
 \diag(MU)=(0,-K_{\ell j}V_{\ell j}/V_{jj})^T ,
\]
contradicting $\tr(HMU)\ge0$. Convexity of $\mathcal C_B$ now fixes
all off-diagonal signs.

To compare signs, take an extreme point $V$ of $\mathcal C_B$.
By Pataki's bound \cite[Theorem~2.1]{Pataki}, the four linear constraints
give $\operatorname{rank} V\le2$. Rank one would give $V=vv^T$ with
$v_i^2=V_{ii}>0$ and $(Bv)_iv_i=0$ for all $i$, forcing $Bv=0$, a contradiction.

Write $V=FF^T$ with $F$ of size $3\times2$ and rank two.
Corresponding rows of $BF$ and $F$ are orthogonal, so
$BF=\diag(\kappa_i)FJ$ for a quarter-turn $J$, with $\kappa_i\ne0$ since $K$ has
no zero row. Choose the orientation so that $D_*=\diag(1/\kappa_i)$ has
positive determinant $\Delta$. Since $D_*BF=FJ$, the eigenvalues of
$D_*B$ are $\pm i$ and $\delta\Delta$. Hence $D_*$ cannot be positive
and has exactly one positive entry $d_s$. Writing $d_i=(D_*)_{ii}$,
we obtain
\[
 a_sd_s=\delta\Delta+\sum_{i\ne s}a_i|d_i|,\qquad
 m_s/d_s=1/\Delta+\sum_{i\ne s}m_i/|d_i|
\]
from the trace and the sum of the second-order principal minors.
Multiplication gives \eqref{dom}, which determines $s$ uniquely.
Finally $K=\diag(\kappa_i)FJF^T$ gives
$K_{si}K_{is}=-\kappa_s\kappa_i(FJF^T)_{si}^2>0$ for $i\ne s$.
The fixed signs extend this conclusion to all of $\mathcal C_B$.
\end{proof}

\section{A scalar correction}

With $Q$ as in \eqref{sep}, set $W=W_P+k\lambda\Psi(r)$ and
$\phi=\Psi'$. Then
\[
 -\dot W_P=Q+kT,\qquad
 -\dot W=Q+k\bigl(T-\lambda\phi(r)\dot r\bigr).
\]
We make the bracket nonnegative for three choices of $T$.
In Section~\ref{two} we use Lemma~\ref{sign} to choose one with
$\ip{T}<0$ throughout $\mathcal C_B$.

Let $r=v-u$, $X=f(u)$ and $Y=g(v)$, where $f,g\in C^1(\R)$ vanish
at zero and have positive derivatives. We shift $X,Y$ to vanish at
the energy minimum on each line $v-u=r$. This minimum, an infimal
convolution \cite[Sec.~5]{Rock}, also bounds the correction when $\lambda<0$.

\begin{lemma}\label{scalar}
Let $A,C\ge0$ with $A+C>0$. There is a strictly increasing $C^1$ function
$\phi$, with $\phi(0)=0$, such that
\[
 \widehat X=X+C\phi(r),\qquad \widehat Y=Y-A\phi(r)
\]
have the same strict sign or vanish together. With $\Psi=I_\phi$,
\begin{equation}\label{min}
 AC\Psi(r)=\min_{v-u=r}\{A I_f(u)+C I_g(v)\}.
\end{equation}
\end{lemma}

\begin{proof}
The equation $Af(u_0)+Cg(u_0+r)=0$ has a unique root between $0$
and $-r$, endpoints included. Since $(-C,A)$ spans the orthogonal
complement of $(A,C)$, the identity
\[
 (f(u_0),g(u_0+r))=(-C,A)\phi(r)
\]
defines $\phi$ uniquely, including when $AC=0$. Both $\widehat X$ and
$\widehat Y$ have the sign of $u-u_0$. Writing $f'=f'(u_0)$ and $g'=g'(u_0+r)$, implicit differentiation gives
\[
 u_0'=-\frac{Cg'}{Af'+Cg'},\qquad
 \phi'=\frac{f'g'}{Af'+Cg'}>0 .
\]
The minimum in \eqref{min} occurs at $u_0$, has derivative
$Cg(u_0+r)=AC\phi(r)$ and vanishes at zero.
\end{proof}

Since $\phi$ is strictly increasing and $\phi(0)=0$, $\Psi(r)$ grows
at least linearly as $|r|\to\infty$, even if $AC=0$.
For $L=AX+CY=A\widehat X+C\widehat Y$ the last column is nonnegative.
\begin{equation}\label{table}
\begin{array}{c|c|c|c}
 \dot r&T&\lambda&T-\lambda\phi(r)\dot r\\ \hline
 L&XL&-C&\widehat X L\\
 L&YL&A&\widehat Y L\\
 AX-CY&XY&1&\widehat X\widehat Y+AC\phi(r)^2
\end{array}
\end{equation}
Equality forces $\widehat X=\widehat Y=0$, hence $L=0$. In the last row
it also gives $AC\phi(r)^2=0$, so $\dot r=-2AC\phi(r)=0$ there as well.

\section{Proof of Theorem~\ref{main}}

To ensure positive principal minors, take $B_\ep=B+\ep I$ along
a sequence $\ep\downarrow0$.
If $\mathcal C_{B_\ep}$ is empty along a subsequence, normalize the
diagonal weights in \eqref{sep} with $k=0$ to have trace one and
pass to a limit to obtain \eqref{plain}. Otherwise, by Lemma~\ref{sign},
after passing to a subsequence and relabelling we may take $s=1$.
Inequality \eqref{dom} persists in the limit, so $a_1,m_1>0$.

After each change of coordinates, $B,y,z$ denote the transformed
quantities and $a_i,m_i,\delta$ refer to the current $B$. Under \eqref{scale}, $a_im_i$ and $\delta$
acquire the same factor $\det R$, while $V$ and $K$ become $SVS$
and $SRKS$ up to the same positive factor. Write $y=(u,v,w)^T$ and
$z=(X,Y,Z)^T=(f(u),g(v),j(w))^T$. Irreducibility leaves two cases.

\subsection{Two nonzero off-diagonal entries in the first row}\label{two}

\proofstep{Normalization}
To eliminate $Z$ from $\dot r$ for $r=v-u$, we make the third
entries of the first two rows equal. Work first with $B_\ep$,
suppressing $\ep$. In \eqref{scale} take
$R=\diag(1/b_{11},1,1)$ and $S=\diag(1,b_{12}/b_{11},b_{13}/b_{11})$.
This gives
\[
 \begin{pmatrix}1&1&1\\d_0&b_0&\xi\\e&q&c\end{pmatrix},
 \qquad d_0<b_0,\quad e<c,\quad \xi q<b_0c .
\]
To bring $\xi$ to $1$ by positive row scaling, we need $\xi>0$
after possibly interchanging $2,3$. If $\xi,q\le0$, then \eqref{dom} gives
$b_0c\ge b_0c-\xi q>b_0(c-e)+c(b_0-d_0)$, hence
$d_0/b_0+e/c>1$. Both ratios are less than one, so both are positive.
This gives
\[
 \delta=(b_0-d_0)(c-e)-(\xi-d_0)(q-e)
 \le (b_0-d_0)(c-e)-d_0e<0 ,
\]
contrary to $\delta>0$.
We can thus arrange $\xi>0$ and $q\le c$.
Indeed, at most one of $\xi,q$ exceeds its row diagonal since $\xi q<b_0c$,
and if one does we choose it as $\xi$.
Divide row two by $\xi$ and put $d=d_0/\xi$, $b=b_0/\xi$. Then
\[
 B=\begin{pmatrix}1&1&1\\d&b&1\\e&q&c\end{pmatrix},\qquad
 b>d,\quad c>e,\quad q\le c,\quad bc>q .
\]
For a fixed ordering the scalings have nonsingular limits.
Indeed, in terms of the entries before scaling, $b_{11}$ has a positive
limit and $\xi=b_{12}b_{23}/b_{13}$ is independent of $\ep$.

\proofstep{Choice of $T$}
Now $\dot r=(1-d)X+(1-b)Y$. If $d<1<b$, set $A=1-d$ and
$C=b-1$. This gives the last row of \eqref{table}, with $T=XY$.
To prove $\ip{T}=V_{12}<0$, suppose $V_{12}\ge0$. Since $V_{13}=-V_{11}-V_{12}$,
\[
 K_{31}=-(c-e)V_{11}-(c-q)V_{12}<0 .
\]
By Lemma~\ref{sign}, $K_{13}<0$, and $K_{12}+K_{13}=(BVB^T)_{11}\ge0$ gives
$K_{12},K_{21}>0$. But these two inequalities read
$AV_{12}>CV_{22}$ and $CV_{12}>AV_{11}$, contradicting
$V_{12}^2\le V_{11}V_{22}$.

In the remaining cases we may arrange $d<b\le1$. If $1\le d<b$, exchange
the first two coordinates and apply \eqref{scale} with
$S=\diag(b,d,1)$ and $R=S^{-1}$. Thus
\[
 \widetilde y=(v,u,w)^T,\qquad \widetilde z=(bY,dX,Z)^T,\qquad
 \widetilde B=\begin{pmatrix}1&1&1\\1/b&1/d&1\\q/b&e/d&c\end{pmatrix}.
\]
Since $1\le d<b$ and $b,d$ have finite limits, the limiting scaling
is nonsingular. The distinguished index becomes $2$. The sign relation
persists because $(\widetilde K_{12},\widetilde K_{21})$ is a positive
multiple of $(dK_{21},bK_{12})$.

To bound the new first coordinate we shall need
$(\widetilde B^{-1})_{11}>0$ in the limit. Indeed,
$\widetilde m_1=(c-e)/d$ stays positive. Otherwise $q\le c=e$
in the limit and the determinant before the exchange satisfies
\[
 \delta=(b-d)(c-e)+(1-d)(e-q)\le0,
\]
a contradiction.

Dropping tildes after any exchange, set $A=1-d$, $C=1-b$.
For $r=v-u$ in the current coordinates, $\dot r=L=(Bz)_1-(Bz)_2$ and
\[
 \ip{XL}=-K_{21},\qquad \ip{YL}=K_{12}.
\]
Since $K_{12}$ and $K_{21}$ have the same fixed sign, exactly one
of these forms has negative pairing throughout $\mathcal C_B$.

\proofstep{Separation and passage to the limit}
Apply \eqref{sep} with $P=\diag(\alpha,\beta,\gamma)$ and normalize
$\alpha+\beta+\gamma+k=1$. All four coefficients are positive since
$T(e_i)\ge0$ for each choice in \eqref{table}.
For $T=XL$ the correction is $-kC\Psi(r)$, so we need lower
bounds on $\alpha,\beta$. Testing $Q$ on vectors
orthogonal to rows two and one of $B$, respectively, gives
\[
 Q(b,-d,0)=b(b-d)(\alpha-k)>0,\qquad
 Q(1,-1,0)=(b-d)(\beta-k)>0.
\]
Since $b>0$ and $b-d>0$, this gives $\alpha,\beta>k$ before taking limits.

Pass to a convergent subsequence with fixed permutations and row
of \eqref{table}. Denoting the limits by the same letters, we have
\[
 Q=z^TPBz-kT\ge0,\qquad \alpha,\beta,\gamma,k\ge0,\qquad
 m_1=bc-q>0 .
\]
The last inequality follows from \eqref{dom} if there was no exchange
of the first two coordinates, and from the determinant argument otherwise.
Also $A+C>0$, since the first two rows cannot coincide.

\proofstep{Boundedness and forward completeness}
If $k=0$, use \eqref{plain}. Let $k>0$. Since $T(1,1,0)>0$,
$Q(1,1,0)\ge0$ implies $\alpha+\beta>0$. If $\gamma=0$, the absence
of a $Z^2$ term in $Q$ forces the coefficients $\alpha,\beta$ of
$XZ,YZ$ to vanish. Thus $\gamma>0$.

Apply Lemma~\ref{scalar} to the limiting system. By \eqref{table},
$W=W_P+k\lambda\Psi(r)$ is nonincreasing. In the first two rows
$A\ge C\ge0$, so $A>0$. In the second and third rows $\lambda>0$,
and $W$ controls $w,r$ and at least one of $u,v$, hence all coordinates.

In the first row $\lambda=-C\le0$. Using $\alpha,\beta\ge k$ and
dividing \eqref{min} by $A>0$ gives
\[
 W\ge(\alpha-k)I_f(u)+(\beta-kC/A)I_g(v)+\gamma I_j(w)\ge0 .
\]
The middle coefficient is positive. Otherwise $\beta=k$ and $d=b$,
so $Q(X,1-X,0)=(\alpha-k)X+kb\ge0$ for all $X$ forces $\alpha=k$.
Now $Q(1,-1,Z)=\gamma Z(e-q+cZ)\ge0$ forces $e=q$, contrary to
invertibility. Hence $v,w$ are bounded. To isolate $X$ and bound $u$, take the
first component of $B^{-1}\dot y=-z$. Then
\[
 \sigma=(B^{-1}y)_1=\frac{bc-q}{\delta}u+O(1),\qquad
 \dot\sigma=-f(u).
\]
Since $(bc-q)/\delta>0$, we have $\sigma\dot\sigma<0$ whenever
$|\sigma|$ exceeds the bound on the remainder. This bounds $\sigma$
and hence $u$. In all three cases boundedness gives forward
completeness and precompactness.

\proofstep{The largest invariant set}
On any orbit in $\{\dot W=0\}$, $Q\ge0$ and $k>0$ force equality
in \eqref{table}. Thus $\dot r=0$ and $\widehat X=\widehat Y=0$, so
$u=u_0(r)$ and $v=u+r$ are constant. Then $\dot u=-X-Y-Z=0$ fixes $w$.
Since $B$ is invertible, the only such orbit is the origin.
LaSalle's invariance principle \cite{LaSalle} gives convergence.

\subsection{One nonzero off-diagonal entry in the first row}

\proofstep{Choice of weights}
Here \eqref{dom} allows us to work directly with the unperturbed
matrix and complete the square.
Take $b_{12}\ne0$, $b_{13}=0$. Then $b_{23}\ne0$, since otherwise
$a_1m_1=a_2m_2$. To normalize the entries $b_{11},b_{12},b_{23}$,
use \eqref{scale} with $R=\diag(1/b_{11},1,1)$ and
$S=\diag(1,b_{12}/b_{11},b_{12}b_{23}/b_{11})$. This gives
\[
 B=\begin{pmatrix}1&1&0\\d&h&1\\-a&-b&\ell\end{pmatrix},\qquad
 m=h-d\ge0,\quad h,\ell\ge0,\quad \delta=\ell m+b-a>0 .
\]
Here $m_1=h\ell+b$, $m_2=\ell$ and $m_3=m$, so \eqref{dom} gives
$b\ge\ell m+\delta>0$. For $P=\diag(\alpha,\beta,1)$ the coefficients
of $YZ,XY,Y^2$ in the dissipation are $\beta-b,\alpha+\beta d,\beta h$.
To eliminate $YZ$ and form $bh(X+Y)^2$, take $\beta=b$ and
$\alpha=2bh-bd=b(h+m)$. Thus
\[
 W_P=b(h+m)I_f(u)+bI_g(v)+I_j(w),\qquad
 -\dot W_P=bh(X+Y)^2+bmX^2+\ell Z^2-aXZ .
\]

\proofstep{Choice of correction}
To treat $-aXZ$, choose $r=-w-bu$ so that $Y$ cancels in $\dot r$.
With $N=-Z$ and $\eta=a-b=\ell m-\delta$ we have
$\dot r=-\eta X-\ell N$. Use the absolute values of these coefficients
as weights $A=|\eta|$, $C=\ell$ in Lemma~\ref{scalar}, applied to $bu,-w$
with functions $f(\cdot/b),-j(-\cdot)$. Here $A+C>0$ since $\delta>0$.

For $k\ge0$ set $W=W_P+k\Psi(r)$ and abbreviate $\phi(r)$ by $\phi$.
Isolating the nonnegative product from Lemma~\ref{scalar} gives
\begin{align*}
 -\dot W&=bh(X+Y)^2+k(X+\ell\phi)(N-A\phi)+\mathcal R,\\
 \mathcal R&=bmX^2+\ell G+(a-k)XN+k(\eta+A)X\phi,\qquad
 G=N^2+kA\phi^2 .
\end{align*}
The identity
\[
 (A+k)G=A(N+k\phi)^2+k(N-A\phi)^2
\]
suggests combining the mixed terms into a multiple of $X(N+k\phi)$.
We therefore set $a-k=\eta+A=2\tau$, so
\[
 k=b-A\ge2\min(\ell m,\delta)\ge0,\qquad \tau=\max(\eta,0).
\]
If $k=0$, then $\ell m=0$, $b=\delta$ and $a=0$, so \eqref{plain}
applies. Suppose $k>0$. Since $A+k=b$, $\tau^2=A\tau$ and
$\tau\le\ell m$, the identity gives $\tau^2(N+k\phi)^2\le b\ell mG$.
Hence
\[
 \mathcal R=bmX^2+\ell G+2\tau X(N+k\phi)
 \ge\bigl(\sqrt{bm}\,|X|-\sqrt{\ell G}\bigr)^2\ge0 .
\]

\proofstep{Boundedness and convergence}
Even if $h+m=0$, the bound
$bI_g(v)+I_j(w)+k\Psi(r)\le W(y(t))\le W(y(0))$ controls $v,w,r$ and hence
$u=-(w+r)/b$. At zero dissipation the product gives
$X=-\ell\phi$, $N=A\phi$. Substitution yields
\[
 \mathcal R=b\ell(\ell m+A-2\tau)\phi^2=b\ell\delta\phi^2 .
\]
Thus $X=0$, since either $\ell=0$ or $\phi=0$.
On any orbit in the zero-dissipation set the first two equations
give $Y=0$ and $Z=0$ in turn. LaSalle's principle again gives
convergence to the origin.\hfill$\square$

\paragraph{Acknowledgements.}
We initially sought a counterexample by adapting the nine-cycle construction
in \cite{WSD}. Although this search was unsuccessful, it led us to study
the covariance matrix $V=\overline{zz^T}$ of a hypothetical positive
periodic orbit. The identity $\operatorname{diag}(BV)=0$ revealed a
connection with the dual characterization of diagonal stability. We thank
OpenAI's Codex for helping us uncover this connection, identify the sign
structure in Lemma~\ref{sign}, and develop the correction to the classical
Volterra Lyapunov function.

\end{document}